\documentclass[11pt]{article}
\usepackage{graphicx} % Required for inserting images

\usepackage{setspace}

\usepackage{amsmath}
\usepackage{amssymb}
\usepackage{amsthm}
\usepackage{mathtools}
\usepackage{empheq}
\usepackage{enumitem}
\usepackage{titlesec}
\usepackage{graphicx}
\usepackage{caption}
\usepackage{subcaption}
\usepackage{diagbox}
\usepackage{hyperref}

\usepackage[T1]{fontenc}
\usepackage[utf8]{inputenc}
\usepackage{comment}
\usepackage{indentfirst}
\usepackage[top=1.25in,left=1.25in,right=1.25in]{geometry}

\numberwithin{equation}{section}

\title{\Large{\uppercase{\bf The polyhedra with given automorphism group and minimal number of vertices}}}
\author{\Large{Riccardo W. Maffucci}}
\date{}
\newcommand{\Addresses}{  
		R.W.~Maffucci, \textsc{Dipartimento di Matematica, Universit\`a di Torino\\\indent Via Carlo Alberto 10, Turin 10123, Italy}\par\nopagebreak\vspace{-0.35cm}
		\textit{E-mail address}, R.W.~Maffucci: \href{mailto:riccardowm@hotmail.com}{\texttt{riccardowm@hotmail.com}}
  }

\def\a{\text{Aut}}
\def\z{\mathbb{Z}}
\def\d{\mathbb{D}}
\def\v{\varphi}
\def\vv{\langle\varphi\rangle}
\def\fa{\mathfrak{A}}
\def\fs{\mathfrak{S}}
\def\lr{\langle U\rangle}
\def\h{\mathcal{H}}
\def\st{\text{stab}}

\newtheorem{thm}{Theorem}[section]
\newtheorem{lemma}[thm]{Lemma}
\newtheorem{prop}[thm]{Proposition}
\newtheorem{rem}[thm]{Remark}

\begin{document}
\titleformat{\section}
  {\Large\scshape}{\thesection}{1em}{}
\titleformat{\subsection}
  {\large\scshape}{\thesubsection}{1em}{}
\maketitle
\Addresses

\begin{abstract}
Let $G$ be a polyhedron (planar, $3$-connected graph) with $p$ vertices, and automorphism group $\a(G)$. For every attainable $\a(G)$, we find the minimal $p$, and construct all corresponding solutions $G$.

The nature of this problem creates an interesting interplay between spherical geometry, abstract algebra, and graph theory.
\end{abstract}

%\tableofcontents

\section{Main result}
\label{sec:mr}

%is about finite, simple graphs, with no multiple edges or loops.

This paper deals with automorphism groups of (spherical) polyhedra. We identify a polyhedron with its wireframe ($1$-skeleton). The Rademacher-Steinitz Theorem established a one-to-one correspondence between these wireframes and the class of planar, $3$-connected graphs (a graph on more than $k$ vertices is called $k$-connected if, however one removes fewer than $k$ vertices, the result is a connected graph). We will use the term `polyhedron' both for the solid and for its corresponding graph.

Within the class of planar graphs, the $3$-connected ones have the most remarkable properties. They have a unique spherical immersion (an observation due to Whitney \cite{whitney1932non}). It follows that their planar dual is uniquely determined. Further, the dual of a polyhedron $G$ is also a polyhedron, that we will denote by $G^*$. If a planar graph $G$ is embedded in the sphere, then the surface of the sphere is partitioned by $E(G)$ into {\em regions}. If $G$ is a polyhedron, these regions correspond naturally to the faces of the solid $G$, and to the vertices of $G^*$. The class of polyhedra may be constructed iteratively via Tutte's algorithm \cite{andreis2026note,tutte1961theory}. For a more detailed account of the class of polyhedral graphs, we refer the interested reader to \cite[Introduction]{maffucci2025deza}.

Let $A$ be a group. Throughout, we will use the shorthand
\[2A:=A\times\z_2.\]

By a theorem of Babai \cite{babai1993abstract} and Mani \cite{mani1971automorphismen}, a group is the automorphism group of a polyhedron if and only if it belongs to one of the following disjoint sets,
\begin{align}
	\label{eq:gr}
&\notag\{\z_n, n\text{ odd}, n\geq 1\},\ \{\z_n, 4\mid n\},\ \{2\z_n, n\geq 1\},\\&\notag
\{\d_n, n\text{ odd}, n\geq 3\},\ \{\d_n, 4\mid n\},\ \{2\d_n, n\geq 2\}\\
&\{\fa_4,2\fa_4,\fs_4,2\fs_4,\fa_5,2\fa_5\},
\end{align}
where $\d_n$ is the dihedral group with $2n$ elements, $\fs$ the symmetric group, and $\fa$ the alternating group. Note that, if $n$ is odd, then $2\z_n\simeq\z_{2n}$ and $2\d_n\simeq\d_{2n}$. We also have $\d_1\simeq\z_2$, $\d_2\simeq 2\z_2$, and $2\d_2\simeq\z_2\times\z_2\times\z_2$. The groups \eqref{eq:gr} are the so-called {\em spherical groups}, i.e., the finite subgroups of $O(3)$. For every polyhedron $G$, an element of $\a(G)$ also acts on the faces of $G$, thus
\[\a(G^*)\simeq\a(G).\]
Actually, there is a canonical isomorphism between $\a(G^*)$ and $\a(G)$. This fact may be applied to attack counting problems \cite{mafsp1}.

In this paper, for all of the groups \eqref{eq:gr}, we have computed the minimal number of vertices for a polyhedron with such automorphism group. Furthermore, for each group, we have constructed the full set of corresponding polyhedra with minimal number of vertices.

\begin{thm}
	\label{thm:1}
For every group that is the automorphism group of a polyhedron, the minimal number $X$ of vertices for such a polyhedron, and the full set $Y$ of polyhedra realising $X$ are listed in Table \ref{t:1}.
\end{thm}

\begin{table}[ht]
	\[\begin{array}{|c|c|c|}
		\hline
		&X&Y\\\hline
		\z_1&7&\text{7 solutions}\\\hline
		\z_2&6&\text{2 solutions}\\\hline
		\d_2&6&\text{2 solutions}\\\hline
		\d_3&7&\text{4 solutions}\\\hline
		\d_4&5&\text{square pyramid}\\\hline
		2\d_2&8&\text{1 solution}\\\hline
		2\d_4&10&\text{1 solution}\\\hline
		\z_n, 4\mid n&2n+2&M(2)_n\\\hline
		\z_n, n\text{ odd, }n\geq 3&3n&M(1)_n\\\hline
		2\z_n, n\geq 3&4n&M(3)_n, M(3)_n'\\\hline
		\d_n, 4\mid n, n\geq 8&n&n/2\text{-antiprism}\\\hline
		\d_n, n\text{ odd, }n\geq 5&n+1&n\text{-pyramid}\\\hline
		2\d_n, n\geq 3, n\neq 4&n+2&n\text{-bipyramid}\\\hline
		\fa_4&16&Q(1), Q(2)\\\hline
		2\fa_4&20&R(1), R(2)\\\hline
		\fs_4&4&\text{tetrahedron}\\\hline
		2\fs_4&6&\text{octahedron}\\\hline
		\fa_5&60&\text{snub dodecahedron}\\\hline
		2\fa_5&12&\text{icosahedron}\\\hline		
	\end{array}\]
	\caption{The minimal order $X$ for a polyhedron with a given automorphism group, and the full set of corresponding polyhedra $Y$. The graphs $M(1)_n$, $M(2)_n$, $M(3)_n$, and $M(3)_n'$ are illustrated in Figure \ref{f:m}. The graphs $Q(1)$ and $Q(2)$ are depicted in Figure \ref{f:q}, while $R(1)$ and $R(2)$ appear in Figure \ref{f:r}. The sets of solutions $Y$ for the automorphism groups $\z_1,\z_2,\d_2,\d_3,2\d_2,2\d_4$ are relegated to Appendix \ref{app:a}.}
		\label{t:1}
\end{table}

\begin{figure}[ht]
	\centering
	\begin{subfigure}{0.24\textwidth}
		\centering
		\includegraphics[width=3.25cm]{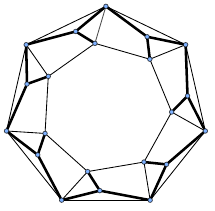}
		\caption{$M(1)_7$.}
		\label{f:m1}
	\end{subfigure}
	\begin{subfigure}{0.28\textwidth}
		\centering
		\includegraphics[width=4.cm]{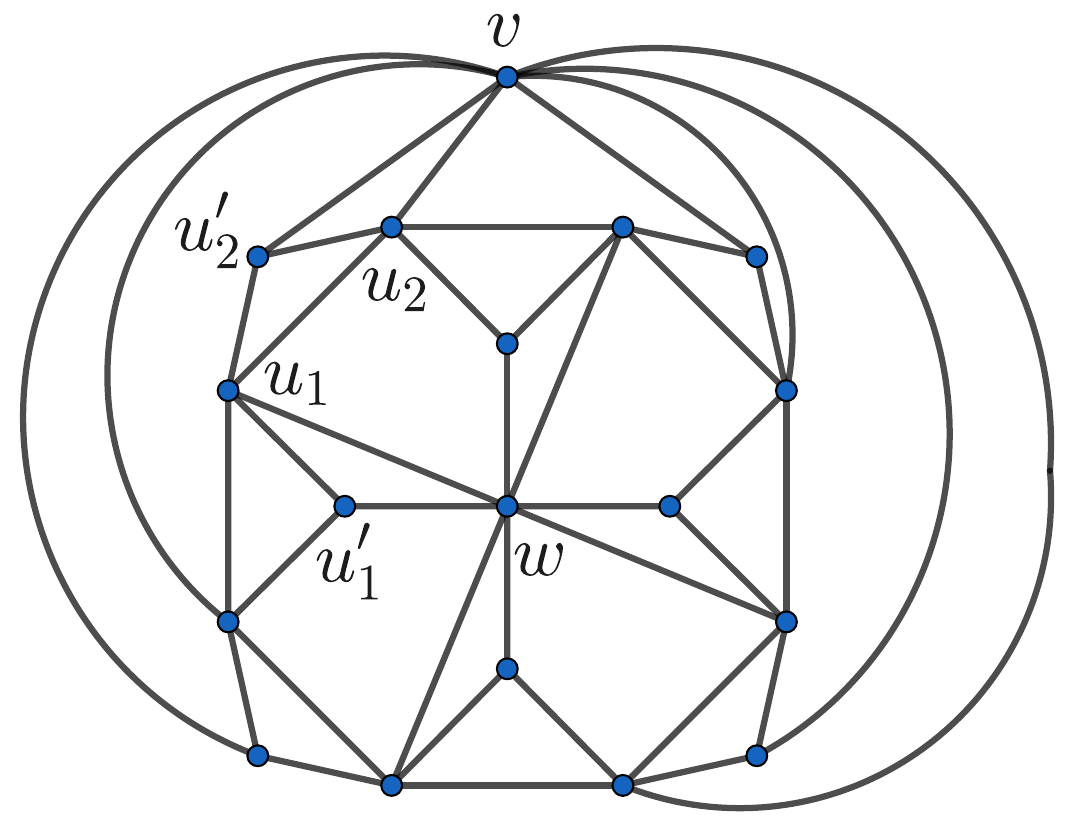}
		\caption{$M(2)_8$.}
		\label{f:m2}
	\end{subfigure}
	\begin{subfigure}{0.45\textwidth}
		\centering
		\includegraphics[width=3.cm]{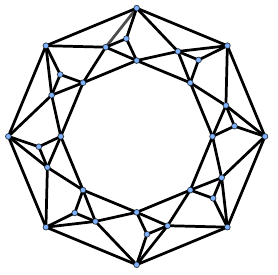}
		\includegraphics[width=3.cm]{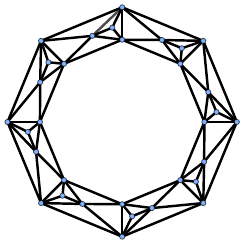}
		\caption{$M(3)_8$ and $M(3)_8'$.}
		\label{f:m3}
	\end{subfigure}
	\caption{Illustrations for the families of polyhedra $M(1)_n$, $M(2)_n$, $M(3)_n$, and $M(3)_n'$.}
	\label{f:m}
\end{figure}

\begin{figure}[t]
	\centering
	\begin{subfigure}{0.48\textwidth}
		\centering
		\includegraphics[width=3.5cm]{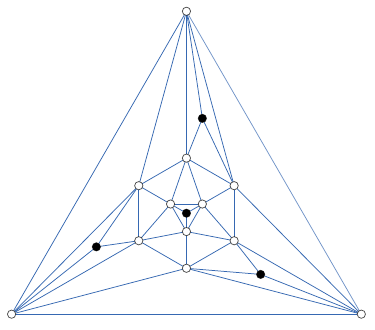}
		\caption{$Q(1)$.}
		\label{f:q1}
	\end{subfigure}
	\begin{subfigure}{0.48\textwidth}
		\centering
		\includegraphics[width=3.5cm]{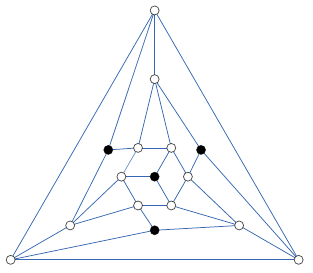}
		\caption{$Q(2)$.}
		\label{f:q2}
	\end{subfigure}
	\caption{The graphs with automorphism group $\fa_4$ and minimal number of vertices. Orbits are highlighted.}
	\label{f:q}
\end{figure}

\begin{figure}[h!]
	\centering
	\begin{subfigure}{0.48\textwidth}
		\centering
		\includegraphics[width=2.75cm]{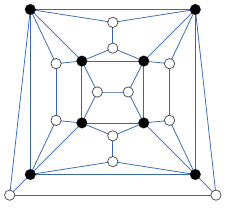}
		\caption{$R(1)$.}
		\label{f:r1}
	\end{subfigure}
	\begin{subfigure}{0.48\textwidth}
		\centering
		\includegraphics[width=3.5cm]{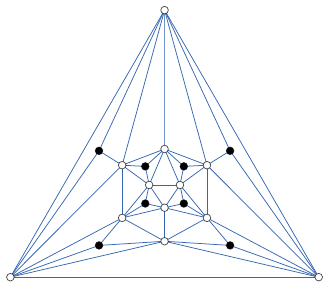}
		\caption{$R(2)$.}
		\label{f:r2}
	\end{subfigure}
	\caption{The graphs with automorphism group $2\fa_4$ and minimal number of vertices. Orbits are highlighted.}
	\label{f:r}
\end{figure}

The rest of this paper (save for Appendix \ref{app:b}) is dedicated to proving Theorem \ref{thm:1}. The first step was to construct all polyhedra with up to $10$ vertices (there are $35207$ of them \cite[Table IV]{dillencourt1996polyhedra}), data available on request. This allowed us to populate Table \ref{t:1} for the rows where $X\leq 10$. Throughout, we will use without mention any fact about polyhedra with up to $10$ vertices.

For the remaining groups, our proof strategy combines ideas from spherical geometry, abstract algebra, and graph theory. Our constructions generate insight on the structure of the polyhedra for each automorphism group.

In Appendix \ref{app:b}, we solve the same problem for the simpler class of Hamiltonian, outerplanar graphs. Their properties are of similar flavour to the class of polyhedra. With an eye to the not-yet-expert reader, we recommend studying Appendix \ref{app:b} first, as a warm-up (possibly after reading Section \ref{sec:ho} that introduces Hamiltonian, outerplanar graphs).

\paragraph{Discussion.} Since Babai and Mani's theorem, and especially over the last few years, there have been several papers on automorphism groups of polyhedra \cite{ghorbani2024automorphism,ghorbani2018polyhedral, hubard2022automorphism, maffucci2026automorphism,mochan2026semiregular} and related topics \cite{daugulis201916,hubard2026two}. In \cite{daugulis201916}, (non-planar) graphs with automorphism groups $\fa_4$ and $\fa_5$ and minimum number of vertices were found, by applying graph transformations to the icosahedron. Polyhedra with few orbits were considered in \cite{hubard2022automorphism,hubard2026two}. Most of the literature cited above focuses on algebraic considerations. In this paper, we have made the effort to instead make extensive use of graph-theoretical arguments, alongside algebra and geometry. We observed that algebraic arguments are especially useful to cleanly rule out existence of solutions in certain scenarios, while graph theoretical constructions come into play in scenarios where solutions do exist.

\paragraph{Terminology.}
All graphs that appear are finite, and have no multiple edges or loops. All groups that appear are finite.
\\
If $G$ is a graph and $u,v\in V(G)$, the notation $u\sim v$ means $uv\in E(G)$.
\\
Throughout, we will assume basic knowledge of the five Platonic and thirteen Archimedean solids. Let $n\geq 3$. The $n$-pyramid is the wheel on $n+1$ vertices. They are at the basis of Tutte's algorithm to generate polyhedra and, more generally, $3$-connected graphs. Pyramids are self-dual. If $n=3$, we obtain the tetrahedron.
\\
The $n$-bipyramid is obtained by gluing two $n$-pyramids at the bases. The $n$-prism is the Cartesian product of the $n$-cycle ($n$-polygon) and $K_2$. Note that the $n$-prism and the $n$-bipyramid are a dual pair. The $4$-bipyramid is the octahedron, and the $4$-prism is the cube.
\\
The $n$-antiprism is obtained from a $2n$-cycle
\[u_1,u_2,\dots,u_{2n}\]
by adding the $n$-cycles $u_1,u_3,\dots,u_{2n-1}$ and $u_2,u_4,\dots,u_{2n}$. The $3$-antiprism is the octahedron.
\\
The {\em elongated} $n$-bipyramid is obtained by gluing an $n$-pyramid on each base of the $n$-prism. The {\em gyroelongated} $n$-bipyramid is obtained by gluing an $n$-pyramid on each base of the $n$-antiprism. The gyroelongated $5$-bipyramid is the icosahedron.
\\
Given a graph $G$ and $V'\subseteq V(G)$, we denote by
\[\langle V'\rangle\]
the subgraph of $G$ {\em spanned} by $V'$, given by all edges with both endpoints in $V'$.
\\
For any group, $\text{id}$ will denote the identity element.

\paragraph{Plan of the paper.} In Section \ref{sec:prel}, we introduce the necessary prior and auxiliary results. Sections \ref{sec:d}, \ref{sec:z}, and \ref{sec:toi} are dedicated to proving Theorem \ref{thm:1} for, respectively, the groups $\d_n$ and $2\d_n$; $\z_n$ and $2\z_n$; $\fa_5$, $\fa_4$, and $2\fa_4$. Solutions for the remaining groups are depicted in Appendix \ref{app:a}. In Appendix \ref{app:b}, we solve the problem of Theorem \ref{thm:1} for the class of Hamiltonian, outerplanar graphs.

\section{Preliminaries}
\label{sec:prel}

\subsection{Basics}

Given a graph $G$, its automorphism group will be denoted by $\a(G)$. Let $u\in V(G)$. We will write $\st(u)$ for the {\em stabiliser} of $u$, the subgroup of $\a(G)$ of automorphisms that fix $u$. The {\em orbit} of $u$ is the set
\[\{v\in V(G) : \exists \v\in\a(G) \text{ s.t. }\v(u)=v\}.\]
Thus $V(G)$ is partitioned into orbits. The well-known orbit-stabiliser theorem asserts that, for every $u\in V(G)$, $|\a(G)|$ is the product of the cardinalities of the orbit of $u$ and of the stabiliser of $u$.

A graph $G$ is {\em vertex-transitive} if for every $u,v\in V(G)$, there exists $\v\in\a(G)$ such that $\v(u)=v$. Intuitively, a vertex-transitive graph `looks the same when observed from every vertex'. The following result is a direct consequence of the definitions of orbit and of vertex-transitivity.

\begin{lemma}
	\label{le:vtr}
	Let $G$ be a graph and $U$ an orbit. Then $\langle U\rangle$ is a vertex-transitive graph.
\end{lemma}

Planar, connected, vertex-transitive graphs have been classified.

\begin{lemma}[{\cite[Theorem 3]{fleischner1979transitive}}]
	\label{le:c1.5}
	Let $G$ be a planar, connected, vertex-transitive graph. Then $G$ is one of the following: $K_1$, $K_2$, a cycle, a Platonic solid, an Archimedean solid, a prism, or an antiprism.
\end{lemma}

We end this section with a couple of observations.

\begin{rem}
	\label{re:pp}
Let $G$ be a Platonic or Archimedean solid. Then $\a(G)\in\{\fs_4,2\fs_4,\fa_5,2\fa_5\}$.
\\
Let
\[W_N,\qquad B_N,\qquad P_N,\qquad A_N\]
be $N$-gonal pyramid, bipyramid, prism, and antiprism respectively.
Then we have
\begin{align*}
	\a(W_N)&\simeq\d_N,\qquad N\geq 4;\\
	\a(B_N)\simeq\a(P_N)&\simeq 2\d_N,\qquad N\geq 3,\ N\neq 4;\\
	\a(A_N)&\simeq\d_{2N},\qquad N\geq 4.
\end{align*}
\end{rem}

\begin{rem}
	\label{re:ban}
	Let $G$ be a polyhedron of smallest order with a given automorphism group. Then
	\[|V(G)|\leq|V(G^*)|.\]
\end{rem}

\subsection{Automorphisms of polyhedra}

%Since every polyhedron is uniquely embeddable in the sphere, then automorphisms of polyhedra may be described by considering finite-order automorphisms of the sphere.

Given a graph $G$ and $u\in V(G)$, the {\em neighbourhood graph} $N(u)$ of $u$ is defined as the subgraph of $G$ spanned by $u$ and its neighbours (vertices adjacent to it).

It is well-known that if an automorphism of a polyhedron fixes a {\em flag} (i.e., a vertex, an edge containing it, and a face containing this edge), then it is the identity \cite{jones1978theory}. In particular, if an automorphism fixes every vertex on a face of a polyhedron, then it is the identity.

Since polyhedra are uniquely embeddable in the sphere, then the concept of (clockwise or counter-clockwise) order of neighbours around a vertex is well-defined.

\begin{lemma}
	\label{le:3nei}
Let $G$ be a polyhedron and $\v\in\a(G)$. If $G$ fixes a vertex and three vertices in its neighbourhood, then $\v=\text{id}$.
\end{lemma}
\begin{proof}
Call $u$ the fixed vertex. Then $\v(N(u))=N(u)$. The order of these neighbours around $u$ is maintained under $\v$ (and a priori may be reversed, clockwise becoming counter-clockwise). By assumption, three elements of $N(u)$ are also fixed by $\v$, hence in fact, all elements of $N(u)$ are fixed under $\v$. Now, fixing a vertex and every vertex in its neighbourhood is equivalent to fixing every vertex on a face of $G^*$. Thus $\v=\text{id}$.
\end{proof}

We now deduce the following.

\begin{lemma}
	\label{le:sub}
	Let $G$ be a polyhedron, and $U$ an orbit consisting of vertices of degree at least $3$. Then $\a(G)$ is a subgroup of $\a(\lr)$.
	%Let $G$ be a polyhedron, and $V'$ be a subset of $V=V(G)$ that is invariant under $\a(G)$. Suppose that $\langle V\setminus V'\rangle$ contains a vertex $u$ and three of its neighbours. Then $\a(G)$ is a subgroup of $\a(\langle V\setminus V'\rangle)$.
\end{lemma}
\begin{proof}
Let $\v\in\a(G)$. We consider its restriction $\v_\text{res}$ to $\lr$. The map $\v\mapsto\v_\text{res}$ is a group homomorphism from $\a(G)$ to $\a(\lr)$. To see that it is injective, we impose $\v_\text{res}=\psi_\text{res}$. Fix $u\in U$. As $\deg_\lr(u)\geq 3$, then $u$ and at least three of its neighbours have the same image under $\v$ and $\psi$. Applying Lemma \ref{le:3nei} to the automorphism $\psi^{-1}\v$, we deduce that $\v=\psi$, thus the restriction map is indeed injective.
\end{proof}

We also record the following useful result.
\begin{lemma}
	\label{le:orb}
	Let $G$ be a polyhedron with exactly two orbits $U$ and $U'$. If $\lr$ is disconnected, then it is outerplanar. %Moreover, in the planar immersion of $\langle U\rangle$, every vertex of $U'$ lies in the external region.
\end{lemma}
\begin{proof}
By contradiction, let $\lr$ be disconnected and not outerplanar. By $3$-connectivity of $G$, at least $3$ vertices of $U'$ lie in the external region of $\lr$. Then by vertex-transitivity of $\langle U'\rangle$, in fact all vertices of $U'$ lie in the external region of $\lr$. Then by planarity of $G$, the vertices not on the external region of $\lr$ have no neighbours in $U'$, contradicting the vertex-transitivity of $\lr$.
\end{proof}

\subsection{Order-preserving or -reversing}

Let $G$ be a polyhedron and $\v\in\a(G)$. Then either $\v$ fixes the order (clockwise or counter-clockwise) of vertices around every face, or it reverses it in every face. This follows from the uniqueness of spherical embedding, and from the fact that, if we take two adjacent faces of $G$, then $\v$ either preserves orientation in both or in neither. We will call these types of automorphisms {\em orientation-preserving} and {\em orientation-reversing} respectively.

Equivalently, one defines the {\em orientation character} group homomorphism
\[\chi : \a(G)\to\{\pm 1\},\]
mapping elements to $+1$ if and only if they preserve orientation. Note that the composition of two orientation-preserving or -reversing automorphisms preserves orientation, while the composition of an orientation-preserving element and an orientation-reversing one reserves it. We immediately deduce the following.

\begin{lemma}
	\label{le:index}
	Let $G$ be a polyhedron. Suppose that $\a(G)$ has no subgroup of index $2$ (i.e., of cardinality equal to half the cardinality of the group). Then every element of $\a(G)$ is order-preserving.
\end{lemma}

Recall that the {\em order} of a group element $\v$ is the smallest positive integer $m$ such that $\v^m=\text{id}$. The cyclic group generated by $\v$ is
\[\langle\v\rangle:=\{\text{id},\v,\v^2,\dots,\v^{m-1}\}\simeq\z_m.\]
Note that every automorphism of odd order is orientation-preserving.

Using Babai and Mani's theorem, to understand automorphisms of polyhedra, we need to understand finite-order automorphisms of the sphere.

\begin{lemma}[{cf.\ \cite[Section 5]{klavik2022jordan}}]
	\label{le:ke}
	In the sphere, an automorphism of order $2$ is either a rotation, that fixes exactly two antipodal points of the sphere (those on the axis of rotation), or a reflection about a great circle, that fixes exactly this great circle, or the antipodal map, with no fixed points.
\end{lemma}
Rotations are orientation-preserving maps, whereas reflections and the antipodal map are orientation-reversing.

\begin{lemma}
	\label{le:pres}
Let $G$ be a polyhedron and $n\geq 3$. Let $\a(G)\in\{\z_n,\d_n\}$ with $n$ odd, or $\a(G)\in\{2\z_n,2\d_n\}$. Then there exists $\v\in\a(G)$ of order $n$ that preserves orientation.
\end{lemma}
\begin{proof}
For $\a(G)\simeq\z_n$, $n$ odd, we use Lemma \ref{le:index}. For $\a(G)\simeq\d_n$, $n$ odd, we take generators $\v$ and $\psi$, of orders $n$ and $2$ respectively, and that do not commute. Then $\langle\v\rangle$ is mapped to $+1$ under the orientation character $\chi$. Similarly, for $\a(G)\in\{2\z_n,2\d_n\}$, $n$ odd, we have $\chi(\v,id)=+1$, where $\v$ is a generator of order $n$. The case $\a(G)\in\{2\z_n,2\d_n\}$, $n$ even, is most conveniently inspected via spherical geometry \cite[Section 5]{klavik2022jordan}. The group $2\z_n$ consists of $n$ rotations and their compositions with the antipodal map. The group $2\d_n$ contains these $n$ rotations as well.
\end{proof}

On the other hand, let $\a(G)\simeq\z_n\simeq\vv$, with $4\mid n$. Then it may be possible to map the even powers of $\v$ to $+1$ and the odd powers to $-1$, so that $G$ has no orientation-preserving automorphism of order $n$. An example is given by $M(2)_n$.

\begin{lemma}
	\label{le:am+b}
Let $G$ be a polyhedron, and $\v\in\a(G)$ be of order $m\geq 3$. Suppose either that $m\not\equiv 2\pmod 4$, or that $\v$ preserves orientation. Then there exist a positive integer $n_1$ and an integer $n_2\in\{0,1,2\}$ such that
\[|V(G)|=n_1m+n_2.\]
In particular, $|V(G)|\geq m$.
\end{lemma}
\begin{proof}
Suppose that $\v$ preserves orientation. In the sphere, an orientation-preserving automorphism is a rotation. Then $\v$ fixes exactly two points, where the axis of rotation intersects the sphere. Thereby, $\v$ has at most two orbits or cardinality one, while every other orbit has cardinality $m$ \cite[Section 5]{klavik2022jordan}.

Now suppose instead that $m\not\equiv 2\pmod 4$. If $m$ is odd, then $\v$ preserves orientation. Lastly, if $4\mid m$ and $\v$ reverses orientation, then $\v$ is the composition of a rotation of order $m$ and the antipodal map \cite[Section 5]{klavik2022jordan}. Then $\v$ swaps two points, where the axis of rotation intersects the sphere, while every other orbit has cardinality $m$.
\end{proof}

%We say that a graph $G$ with vertex labelling
%\[V(G)=\{u_0,u_1,\dots,u_{p-1}\}\]
%is {\em circulant} if there exists a (possibly empty) set of {\em jumps} $J=\{j_1,j_2,\dots,j_{|J|}\}$ such that
%\[u_iu_k\in E(G)\Leftrightarrow |i-k|\equiv j\pmod p,\ \text{ for some } j\in J.\]

%\begin{lemma}
%	\label{le:c1}
%	Let $G$ be a polyhedron, and $\a(G)\in\{\z_n,\d_n\}$, $n\geq 1$. Then every orbit of cardinality $n$ is a circulant graph.
%\end{lemma}

%A circulant graph is vertex-transitive \cite{}. Planar, connected, vertex-transitive graphs \cite{fleischner1979transitive}, and planar, connected, circulant graphs \cite{heuberger2003planarity} have been classified. The circulant ones have at most two jumps.

%\begin{lemma}[{\cite[Theorem 3]{fleischner1979transitive}}]
%	\label{le:c1.5}
%	Let $G$ be a planar, connected, vertex-transitive graph. Then $G$ is one of the following: $K_1$, $K_2$, a cycle, a Platonic solid, an Archimedean solid, a prism, or an antiprism.
%\end{lemma}

%\begin{lemma}[{cf.\ \cite[Theorem 23]{heuberger2003planarity}}]
%	\label{le:c2}
%	Let $G$ be a planar, connected, circulant graph. Then $G$ is one of the following: $K_1$, $K_2$, a cycle, the tetrahedron, an odd prism, or an antiprism.%a Platonic solid, an Archimedean solid, a prism, or an antiprism.
%\end{lemma}
%For the odd $n$-prism we may take the jumps $\{2,n\}$, and for the $n$-antiprism we may take $\{1,2\}$.

\subsection{Hamiltonian, outerplanar graphs}
\label{sec:ho}

A graph is {\em Hamiltonian} if it has a cycle containing every vertex. A planar graph is called {\em outerplanar} if it has a planar immersion such that all vertices are on the boundary of one region. 

\begin{lemma}[{\cite[Lemma 3.3]{maffucci2025regularity}}]
	\label{le:ho}
If an outerplanar graph is $2$-connected, then it is Hamiltonian. Such a graph is obtained from a cycle by adding internal diagonals that do not cross each other. It may also be obtained from a polyhedron that contains a dominating vertex (i.e., of graph radius $1$) by deleting the dominating vertex.
\end{lemma}
We will denote by
\[\h\]
the class of Hamiltonian, outerplanar graphs.

\section{Cyclic or dihedral symmetry}
\label{sec:d}

In this section, we suppose that $G$ is a polyhedron with automorphism group
\[\a(G)\in\{\z_n,\ 2\z_n,\ \d_n,\ 2\d_n\},\qquad n\geq 3,\]
and smallest possible number of vertices, denoted by $p$. Let us fix an automorphism $\v$ of order $n$. When $n\equiv 2\pmod 4$, we also impose that $\v$ is orientation-preserving (recall Lemma \ref{le:pres}). Then by Lemma \ref{le:am+b}, one has
\[p=n_1n+n_2,\]
with $n_1$ a positive integer, and $n_2\in\{0,1,2\}$. In particular, $p\geq n$. Our initial strategy will be to consider in turn the various cases for $p$, in increasing order.

\subsection{$p=n$.}
Here $G$ has a unique orbit. By Lemmas \ref{le:vtr} and \ref{le:c1.5}, and Remark \ref{re:pp}, then $G$ is either a prism or an antiprism. If a prism has $n$ vertices, then it is the $n/2$-gonal prism, with $n$ even and $n\geq 6$. For $n\neq 8$, its automorphism group is $2\d_{n/2}$, and for $n=8$ (cube), it is $2\fs_4$. We discard this case.

If an antiprism has $n$ vertices, then it is the $n/2$-gonal antiprism, with $n$ even and $n\geq 6$. For $n\geq 8$, its automorphism group is $\d_{n}$, and for $n=6$ (octahedron), it is $2\fs_4$. We conclude that if $4\mid n$, $n\geq 8$, then $X(\d_n)=n$, and $Y(\d_n)=\{n/2\text{-gonal antiprism}\}$.% Recall that we do not take $n\equiv 2\pmod 4$, since then $\d_n\simeq 2\d_{n/2}$.

\subsection{$p=n+1$.}
We write
\[V(G)=U\cup\{v\},\]
where $U$ is the orbit of a vertex $u\neq v$ under $\v$. Since $\vv$ acts transitively on $U$, then $v$ is adjacent either to none or to all vertices in $U$. It cannot be adjacent to none of them, by connectivity of $G$. It follows that $G-v$ is an outerplanar graph, that is also $2$-connected by $3$-connectivity of $G$. By Lemma \ref{le:ho},
\[G-v\in\h.\]
On the other hand, $G-v=\lr$. By Lemmas \ref{le:vtr} and \ref{le:c1.5}, we deduce that $G-v$ is the $n$-cycle. Thus $G$ is the $n$-pyramid. Recalling Remark \ref{re:pp}, we conclude that if $n$ is odd, $n\geq 5$, then $X(\d_n)=n+1$, and $Y(\d_n)=\{n\text{-pyramid}\}$.

\subsection{$p=n+2$.}
We write
\[V(G)=U\cup\{v,w\},\]
where $U$ is the orbit under $\v$ of a vertex $u\neq v,w$. Similarly to the preceding case, since $\vv$ acts transitively on $U$, then either each element of $U$ is adjacent to exactly one of $v,w$ (scenario 1), or each element of $U$ is adjacent to both of $v,w$ (scenario 2).

\paragraph{Scenario 1.}
In the former case, since $\vv$ acts transitively on $U$, then each of $v,w$ has degree $n/2$ in $G$, thus $n$ is even. Moreover, by $3$-connectivity of $G$, the graph $G-v-w$ is connected, so that by Lemmas \ref{le:vtr} and \ref{le:c1.5}, $G-v-w$ is either the $n$-cycle, or the $n/2$-prism, or the $n/2$-antiprism.
\\
If it is the $n$-cycle, then since $\vv$ acts transitively on $U$, the only possibility is that $v,w$ are each adjacent to alternating elements along the cycle (with $v,w$ on opposite sides of the cycle due to planarity). That is to say, $G\simeq A_{n/2}^*$, the dual of the $n/2$-antiprism (that is referred to in the literature as `antibipyramid', or `trapezohedron', or `pseudo-double-wheel'). %Then $\a(G)\simeq \a(A_{n/2})\simeq\d_n$.
Since $|V(A_n^*)|=2n+2>2n=|V(A_n)|$, we may rule out this possibility via Remark \ref{re:ban}. 
\\
%If, instead, $G-v-w$ is a polyhedron, then it has a face of length at least $n/2$, because both of $v,w$ have degree $n/2$ in $G$. Among the Platonic and Archimedean solids, this occurs only for the tetrahedron ($n=4$), octahedron ($n=6$), cube ($n=8$), and truncated tetrahedron ($n=12$). We may rule out $n=4$, as $v,w$ would have degree $n/2=2$ in $G$. For the truncated tetrahedron, there is only one way, up to isomorphism, to build $G$. The resulting polyhedron has automorphism group $\d_2$.
%\\
If $G-v-w$ is the $n/2$-prism, then $G$ is obtained from an $n/2$-prism by gluing an $n/2$-pyramid on each of its two bases (i.e., $G$ is the elongated $n/2$-bipyramid). Its automorphism group is $2\d_{n/2}$, thus we rule out this case.
\\
We specify that for the triangular prism, there is a priori more than one way to select two faces such that one contains three of the six vertices, and the other contains the remaining three. However, only when $G$ is the elongated triangular prism does $\vv$ act transitively on the two bases of the prism $G-v-w$.
\\
If $G-v-w$ is the $n/2$-antiprism, then $G$ is obtained from an $n/2$-antiprism by gluing an $n/2$-pyramid on each of its two bases (i.e., $G$ is the gyroelongated $n/2$-bipyramid). For $n/2\neq 5$, its automorphism group is $\d_{n}$. For $n/2=5$, it is $2\fa_5$, as $G$ is the icosahedron. Having already established $X(\d_n)$ when $4\mid n$, and since $\d_n\simeq 2\d_{n/2}$ for $n\equiv 2\pmod 4$, we rule out this case.

\paragraph{Scenario 2.}
We are left with the scenario where each element of $U$ is adjacent to both of $v,w$. Thus $G-v-w$ is outerplanar. On the other hand, by $3$-connectivity of $G$, the graph $G-v-w$ is connected. Lemmas \ref{le:vtr} and \ref{le:c1.5} now imply that $G-u-v$ is the $n$-cycle. Consequently, $G$ is the $n$-bipyramid. Recalling Remark \ref{re:pp}, we conclude that if $n\geq 3$, $n\neq 4$, then $X(2\d_n)=n+2$, and $Y(2\d_n)=\{n\text{-bipyramid}\}$.

\section{Cyclic symmetry}
\label{sec:z}

Having obtained $X,Y$ for every case where $\a(G)\in\{\d_n,2\d_n\}$, we may henceforth assume that
\[\a(G)\in\{\z_n,2\z_n\},\qquad n\geq 3.\]
The arguments in Section \ref{sec:d}, together with Lemma \ref{le:am+b}, yield the following.

\begin{prop}
	\label{p:z}
Let $G$ be a polyhedron with $p$ vertices, different from the tetrahedron, octahedron, and icosahedron. Suppose that $\a(G)\not\in\{\d_n,2\d_n\}$. Let $\v\in\a(G)$ be an element of order $n\geq 3$. Suppose either that $n\not\equiv 2\pmod 4$, or that $\v$ is orientation-preserving. Then
\[p\geq 2n.\]
\end{prop}

%Recalling Lemma \ref{le:am+b}, and having already inspected the cases $p\in\{n,n+1,n+2\}$, we deduce that here $p\geq 2n$.

Here is an immediate consequence of Proposition \ref{p:z}. Let $\a(G)=2\z_n$, with $n$ odd, $n\geq 3$. By Lemma \ref{le:pres}, $G$ has an orientation-preserving automorphism of order $2n$. By Proposition \ref{p:z}, we immediately deduce that $p\geq 2(2n)=4n$. The bound is sharp, due to the existence of the graphs $M(3)_n,M(3)_n'$, with $n$ odd, $n\geq 3$, illustrated in Figure \ref{f:m3}.

\subsection{$\z_n$, $n$ odd}

\begin{prop}
	\label{p:znodd}
Let $G$ be a polyhedron with $p$ vertices, and $\a(G)=\z_n$, where $n$ is odd and $n\geq 3$. Then
\[p\geq 3n.\]
Moreover, the bound is sharp, and the unique graph satisfying the bound is $M(1)_n$, illustrated in Figure \ref{f:m1}.
\end{prop}
\begin{proof}
By Lemma \ref{le:am+b} and Proposition \ref{p:z}, we have $p=n_1n+n_2$, for some $n_1\geq 2$ and $n_2\in\{0,1,2\}$. It suffices to rule out $n_1=2$. We consider $\v\in\a(G)$ of order $n$. There are two orbits of cardinality $n$, that we will denote by
\[U=\{u_1,u_2,\dots,u_n\}\qquad\text{ and }\qquad U'=\{u'_1,u'_2,\dots,u'_n\},\]
and $n_2$ other vertices, that we will denote by $v$ if $n_2=1$, and by $v,w$ if $n_2=2$. The labels are considered modulo $n$, and taken so that $\v(u_i)=u_{i+1}$ and $\v(u'_i)=u'_{i+1}$ for every $1\leq i\leq n$.

We write $E(G)$ as the disjoint union
\[E(G)=E(\langle U\rangle)\cup E(\langle U'\rangle)\cup E(G_0)\cup E_{v,w},\]
where $G_0$ is the subgraph of $G$ spanned by the set of edges $E_0$ with one endpoint in $U$ and the other in $U'$, and $E_{v,w}$ is the set of edges with at least one endpoint not in $U\cup U'$.

Let us focus on $G_0$. Every edge of this graph has one endpoint in $U$ and the other in $U'$, thus $G_0$ is bipartite. Since $\vv$ acts transitively on $U$ and $U'$, then each element of $U$ is adjacent to the same number of vertices of $U'$, that we will call $s$, and $U'$ is adjacent to the same number of vertices of $U$, that we will call $s'$. Thus $sn=|E_0|=s'n$, and we actually have $s=s'$. Hence $G_0$ is an $s$-regular graph. Since $G$ is $3$-connected, we have $s\geq 1$. On the other hand, $G_0$ is planar. Since it is also bipartite, it has no triangular regions. It follows that $G_0$ has a vertex of degree at most $3$, implying $s\leq 3$ (indeed: no triangular regions implies that $|E(G)|$ is at least twice the number of regions, while no vertex of degree at most $3$ implies that $|E(G)|$ is at least twice the number of vertices; combining the two conditions contradicts Euler's formula).

If $s=1$, then $G_0\simeq \cup_{i=1}^{n}K_2$, and w.l.o.g., $E_0$ contains the edges
\begin{equation}
	\label{eq:e1}
u_iu'_i\qquad 1\leq i\leq n.
\end{equation}
If $s=2$, then $G_0$ is the disjoint union of cycles (that are all of the same length, as $\vv$ acts transitively on $U$ and $U'$, and this length is even, since $G_0$ is bipartite). In this case, w.l.o.g., $E_0$ contains \eqref{eq:e1} and also the edges
\begin{equation}
	\label{eq:e2}
	u_iu'_{i+a}\qquad 1\leq i\leq n,
\end{equation}
for some fixed $1\leq a\leq n-1$ (with indices taken modulo $n$).

For $s\in\{1,2\}$, consider the map
\[\psi:V(G)\to V(G),\quad u_i\mapsto u_{-i},\quad u'_i\mapsto u'_{-i+a},\qquad\qquad 1\leq i\leq n,\]
where $\psi$ fixes $v,w$, if they are present, and we have set $a=0$ if $s=1$. Let us check that $\psi\in\a(G)$. Using the fact that $\v$ is an automorphism, we have
\begin{align}
	\label{eq:psi1}
\psi(u_i)\sim\psi(u_j)\Leftrightarrow u_{-i}\sim u_{-j}\Leftrightarrow\v^{-(i+j)}(u_j)\sim\v^{-(i+j)}(u_i)\Leftrightarrow u_j\sim u_i
\end{align}
and
\begin{align}
	\label{eq:psi2}
	\notag\psi(u_i)\sim\psi(u'_j)&\Leftrightarrow u_{-i}\sim u_{-j+a}\Leftrightarrow\v^{-(i+j)+a}(u_{j-a})\sim\v^{-(i+j)+a}(u'_i)\Leftrightarrow u_{j-a}\sim u'_i\\&\Leftrightarrow j\in\{i,i+a\}\Leftrightarrow u_i\sim u'_j.
\end{align}
Moreover, crucially, if $n_2=2$, we use the fact that since $n$ is odd, $\v$ preserves orientation, thus it fixes both of $v,w$. It follows that in $G$, each of $v,w$ is adjacent either to none or to all of the vertices of $U$ (and likewise for $U'$). Thereby, indeed $\psi\in\a(G)$. We note that $\psi$ fixes $u_n$, thus it fixes at least $n_2+1$ vertices, so that $\a(G)\not\simeq\z_n$, a contradiction.

Now let $s=3$. Then $G_0$ contains the edges \eqref{eq:e1}, \eqref{eq:e2}, and also
\begin{equation}
	\label{eq:e3}
	u_iu'_{i+b}\qquad 1\leq i\leq n,
\end{equation}
for some fixed $1\leq b\leq n-1$, $b\neq\pm a$. We define $\widetilde{G}$ by contracting in $G_0$ all of the edges \eqref{eq:e1}. Then $\widetilde{G}$ is a planar, $4$-regular graph, with $n$ vertices. By construction, $\v$ acts on $\widetilde{G}$. By Lemmas \ref{le:vtr} and \ref{le:c1.5}, $\widetilde{G}$ is either the $n/2$-antiprism, or an Archimedean solid. Recalling that $n$ is odd, we have reached a contradiction. Thus indeed $p\geq 3n$, as claimed.

%We have proven that $p\geq 3n$. The sharpness of this bound is established, for every odd $n\geq 3$, by the graph $M(1)_n$, illustrated in Figure \ref{f:m1}.

Now let $p=3n$. By Remark \ref{re:ban}, $G$ has at least $3n$ faces, thus by Euler's formula, at least $6n-2$ edges. On the other hand, due to planarity, $G$ has at most $9n-6$ edges. Now the number of edges in each orbit is clearly a multiple of $n$, and moreover, when we add edges of type \eqref{eq:e2} (between two orbits), we always add a multiple of $n$ edges. We deduce that $|E(G)|\in\{6n,7n,8n\}$.

We will construct $G^*$. By Euler's formula, the three options for $|E(G)|$ correspond to $G^*$ having, respectively, $3n+2$, $4n+2$, $5n+2$ vertices. As argued above, there are two orbits of cardinality $1$, that we will denote by $\{v\}$ and $\{w\}$, and moreover, if $v$ is adjacent to a vertex in an orbit of cardinality $n$, then it is adjacent to every vertex in that orbit. By the handshaking lemma,
\begin{equation}
\label{eq:dual}
2|E(G^*)|\geq n+n+3(|V(G^*)|-2),
\end{equation}
thus $|V(G^*)|\neq 5n+2$.

Take $|V(G^*)|=3n+2$. Let $u_i\in U$, $u_i'\in U'$, $u_i''\in U''$, $1\leq i\leq n$ denote the orbits of cardinality $n$ and their elements. By connectivity, w.l.o.g, we may insert the edges
\[u_iu_i',\quad u_i'u_i'',\qquad 1\leq i\leq n.\]
There are at least $n$ edges incident to each of $v,w$. This leaves $2n$ edges unaccounted for, of type \eqref{eq:e2} or adjacent to $v$ or $w$. On the other hand, by $3$-connectivity, every element of $U,U''$ needs two more incident edges. We construct the few possibilities  up to isomorphism where planarity is respected. We observe that in a few cases the automorphism group is $\d_n$ or $2\d_n$. The only case where it is $\z_n$ is $G^*\simeq M(1)_n^*$.

Take $|V(G^*)|=4n+2$. Here \eqref{eq:dual} is an equality, thus every vertex of $G^*$ distinct from $v,w$ has degree $3$. Let $u_i\in U$, $u_i'\in U'$, $u_i''\in U''$, $u_i'''\in U_i'''$, $1\leq i\leq n$ denote the orbits of cardinality $n$ and their elements. Here we may start with either
\[u_iu_i',\quad u_i'u_i'',\quad u_i''u_i''',\qquad 1\leq i\leq n,\]
or
\[u_iu_i',\quad u_iu_i'',\quad u_iu_i''',\qquad 1\leq i\leq n.\]
Exploring the few possibilities for $G^*$, we see that when it is polyhedral, the automorphism group is $\d_n$ or $2\d_n$. We discard the case $|V(G^*)|=4n+2$.
%\begin{figure}[ht]
%	\centering
%	\begin{subfigure}{0.32\textwidth}
%		\centering
%		\includegraphics[width=4.5cm]{m1p1.pdf}
%		\caption{$|V(G^*)|=3n+2$.}
%		\label{f:m1p1}
%	\end{subfigure}
%	\begin{subfigure}{0.32\textwidth}
%		\centering
%		\includegraphics[width=4.5cm]{m1p2.pdf}
%		\caption{$|V(G^*)|=4n+2$, first scenario.}
%		\label{f:m1p2}
%	\end{subfigure}
%	\begin{subfigure}{0.32\textwidth}
%		\centering
%		\includegraphics[width=4.5cm]{m1p3.pdf}
%		\caption{$|V(G^*)|=4n+2$, second scenario.}
%		\label{f:m1p3}
%	\end{subfigure}
%	\caption{Constructions for $G^*$.}
%	\label{f:m1p}
%\end{figure}
\end{proof}

\subsection{$\z_n$, $4\mid n$}

\begin{prop}
	\label{p:zn4}
	Let $G$ be a polyhedron with $p$ vertices, and $\a(G)=\z_n$, with $n\geq 3$. Then
	\[p\geq 2n+2.\]
	Moreover, if $4\mid n$, then the bound is sharp, and the unique graph satisfying the bound is $M(2)_n$, illustrated in Figure \ref{f:m2}.
\end{prop}
\begin{proof}
By Lemma \ref{le:am+b} and Proposition \ref{p:z}, we have $p=n_1m+n_2$, for some $n_1\geq 2$ and $n_2\in\{0,1,2\}$. It suffices to rule out the cases $n_1=2$, $n_2\in\{0,1\}$.
We wish to employ the strategy of Proposition \ref{p:znodd}. Let $\v$ be an element of $\a(G)$ of order $n$. We define $U,U',v,w,G_0$ as in the proof of Proposition \ref{p:znodd}. We note that, in that proof, the assumption that $n$ is odd is used only in two steps: in the scenario $s\in\{1,2\}$ for the case $n_2=2$, and in the scenario $s=3$. Therefore, in the present proposition, when $s\in\{1,2\}$, we already have $p\geq 2n+2$, as claimed.

Now let $s=3$. That is to say, $G_0$ contains the edges \eqref{eq:e1}, \eqref{eq:e2}, and \eqref{eq:e3}, for some $a,b\in\{1,2,\dots,n-1\}$ satisfying $b\neq\pm a$. We consider the map
\[\psi:V(G)\to V(G),\quad u_i\mapsto u_{n-i},\quad u'_i\mapsto u'_{n-i+c},\qquad\qquad 1\leq i\leq n,\]
where $\psi$ fixes $v$, if it is present, and $c\in\{1,2,\dots,n\}$ is to be determined. By \eqref{eq:psi2},
\[\psi(u_i)\sim\psi(u'_j)\Leftrightarrow u_{j-c}\sim u'_i\Leftrightarrow j\in\{i+c,i+(c-a),i+(c-b)\}.\]
Thereby, $\psi$ is an automorphism if and only if there exists $c$ such that, modulo $n$, we have
\[\{c,c-a,c-b\}=\{0,a,b\}.\]
We will now prove that $a,b$ are always such that one may find $c$ with the above property. If $c\equiv a$, then $a\equiv 2b$; if $c\equiv b$, then $b\equiv 2a$ ($c\equiv 0$ leads to $b\equiv\pm a$, impossible). It remains to check that one of these options indeed occurs.

As in the proof of Proposition \ref{p:znodd}, we contract the edges \eqref{eq:e1} of $G_0$, obtaining the $n/2$-antiprism $\widetilde{G}$ (thus here $n\geq 8$), with
\[E(\widetilde{G})=\{u_iu_{i+a},u_iu_{i+b} : 1\leq i\leq n\}.\]
In this graph, $u_n$ is adjacent to $u_a,u_{-a},u_b,u_{-b}$. Moreover, every vertex of $\widetilde{G}$ lies on three triangular faces, thus the neighbourhood graph of $u_n$ contains three of the edges
\[u_{a}u_{-a},\ u_{b}u_{-b},\ u_{a}u_{b},\ u_{-a}u_{-b}\]
(we cannot have the edges $u_{a}u_{-b}$, $u_{b}u_{-a}$ since $a,b\neq 0$). Clearly $u_{a}\sim u_{b}$ if and only if $u_{-a}\sim u_{-b}$, thus either we have the edges
$u_{a}u_{-a},u_{a}u_{b},u_{-a}u_{-b}$, implying $b\equiv 2a$, or we have $u_{b}u_{-b},u_{a}u_{b},u_{-a}u_{-b}$, implying $a\equiv 2b$. Therefore, $\psi$ is indeed an automorphism, contradicting $\a(G)=\z_n$. We have succeeded in proving that, in any case, $p\geq 2n+2$.

%For every $n$ multiple of $4$, the sharpness of this bound is established by the graph $M(2)_n$, illustrated in Figure \ref{f:m2}.

Now let $p=2n+2$. Here $\v$ swaps $v,w$. W.l.o.g, $v\sim u_1$, yielding
\[v\sim u_i, \quad i\text{ odd}; \qquad\qquad w\sim u_i, \quad i\text{ even}.\]
Next, we insert the edges \eqref{eq:e1}. As $n$ is even, we may insert either the edges $vu_i'$, $i$ even, and $wu_i'$, $i$ odd, or vice versa, resulting in the same graph up to isomorphism. We take the former (see Figure \ref{f:m2p}). It has $2n+2$ vertices and $4n$ edges, thus $2n$ faces. Its dual has $2n$ vertices and same automorphism group, contradicting the bound $p\geq 2n+2$. Therefore, the construction is not yet complete. The only edges that one may add, without breaking planarity or the vertex-transitivity of $\langle U\rangle$ and $\langle U'\rangle$, are the following. First option, we add one of the cycles $u_1,u_2,\dots,u_n$ or $u_1',u_2',\dots,u_n'$. The two resulting graphs are clearly isomorphic, and they are $M(2)_n$ of Figure \ref{f:m2}. Here $s=1$, $\langle U\rangle$ is the $n$-cycle and $\langle U'\rangle$ is empty (or vice versa). Second option, we take the edges \eqref{eq:e2} with $a=-1$, resulting in the elongated $n$-bipyramid, of automorphism group $2\d_n$. Third and final option, we take both of the above sets of edges, resulting in the gyroelongated $n$-bipyramid, of automorphism group $\d_n$. We thus discard the second and third options.
\begin{figure}[ht]
	\centering
	\includegraphics[width=10cm]{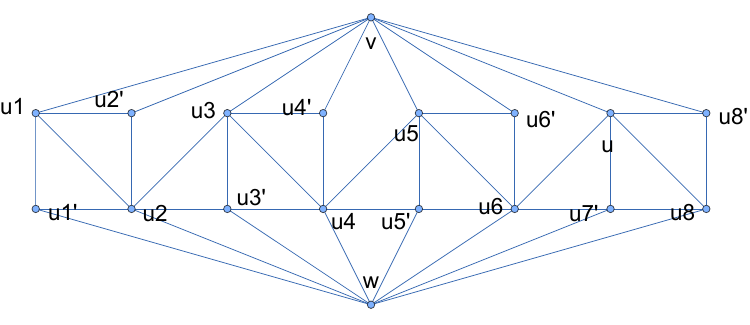}
	\caption{$M(2)_8$, with the edge $u_1u_8$ removed.}
	\label{f:m2p}
\end{figure}

\end{proof}

\subsection{$2\z_n$}

\begin{prop}
	%\label{p:}
	Let $G$ be a polyhedron with $p$ vertices, and $\a(G)=2\z_n$, where $n\geq 3$. Then
	\[p\geq 4n.\]
	Moreover, the bound is sharp, and the only graphs satisfying the bound are $M(3)_n$ and $M(3)_n'$, illustrated in Figure \ref{f:m3}.
\end{prop}
\begin{proof}
As remarked after Proposition \ref{p:z}, it remains to prove the claim for $n$ even. By Lemma \ref{le:am+b} and Proposition \ref{p:z}, we have $p=n_1n+n_2$, for some $n_1\geq 2$ and $n_2\in\{0,1,2\}$. It suffices to rule out the cases $n_1\in\{2,3\}$. We fix an orientation-preserving automorphism $\v$ or order $n$, that exists by Lemma \ref{le:pres}. For $n_1=2$, we proceed as in Propositions \ref{p:znodd} and \ref{p:zn4}. For $s\in\{1,2\}$, we may conclude as in the proof of Proposition \ref{p:znodd}, using the fact that $\v$ preserves orientation. For $s=3$, we may conclude as in the proof of Proposition \ref{p:zn4}. Here for $n_2=2$, we define $\psi$ to fix $v,w$, again using the fact that $\v$ preserves orientation, so that $\v$ also fixes $v,w$.

Henceforth, we may take $n_1=3$. The map $\v$ has $3$ orbits of cardinality $n$, that we will denote by
\[U=\{u_1,u_2,\dots,u_n\}\qquad U'=\{u'_1,u'_2,\dots,u'_n\},\qquad\text{ and }\qquad U''=\{u''_1,u''_2,\dots,u''_n\},\]
and $n_2$ other vertices, that we will denote by $v$ if $n_2=1$, and by $v,w$ if $n_2=2$. The labels are considered modulo $n$, and taken so that $\v(u_i)=u_{i+1}$, $\v(u'_i)=u'_{i+1}$, and $\v(u''_i)=u''_{i+1}$ for every $1\leq i\leq n$.

%We write $E(G)$ as the disjoint union
%\[E(G)=E(\langle U\rangle)\cup E(\langle U'\rangle)\cup E(\langle U''\rangle)\cup E(G_0)\cup E_{v,w},\]
%where $G_0$ is the subgraph of $G$ spanned by the set of edges $E_0$ with endpoints in two distinct orbits of cardinality $n$, and $E_{v,w}$ is the set of edges with at least one endpoint not in $U\cup U'\cup U''$.

Recall that we are inspecting $\a(G)\simeq 2\z_n$, $n$ even, $n\geq 4$. Then there exists $\zeta\in\a(G)$ of order $2$, that commutes with $\v$. W.l.o.g., either $\zeta$ fixes each of $U,U',U''$, or $\zeta$ swaps $U,U'$ and fixes $U''$.

Let $\zeta$ fix each of $U,U',U''$. Suppose that it does not fix every vertex of $U$, and write $\zeta(u_i)=u_{i+a}$, $a\neq 0$, for some $1\leq i\leq n$. As $\zeta$ commutes with $\v$, then \[\zeta(u_{i+1})=\zeta\v(u_i)=\v\zeta(u_i)=u_{i+1+a},\]
thus $\zeta(u_i)=u_{i+a}$ for every $1\leq i\leq n$. Since $\zeta^2=\text{id}$, we have in fact $a=n/2$. Then the map $\v^{n/2}\zeta$ fixes every vertex of $U$. It has order $2$, and commutes with $\v$. We then set $\eta=\zeta$ if $\zeta$ fixes every vertex of $U$, and $\eta=\v^{n/2}\zeta$ otherwise.
\\
By Lemma \ref{le:ke}, $\eta$ is a reflection about a great circle $C$. All elements of $U$ lie on $C$. As $\v$ commutes with $\eta$, then $\v$ is a rotation about the axis perpendicular to $C$. We claim that $\eta$ also fixes every vertex of $U'$. Indeed, assuming not, then as seen above, one has $\eta(u'_i)=u'_{i+n/2}$ for every $1\leq i\leq n$. Then $u'_i$ and $u'_{i+n/2}$ lie on opposite hemispheres w.r.t.\ $C$. On the other hand, as $\v$ is a rotation about the axis perpendicular to $C$, then $u'_i$ and $u'_{i+n/2}$ lie on the same hemisphere w.r.t.\ $C$, a contradiction. We conclude that $\eta$ fixes every vertex of $U,U',U''$. Since $\eta\neq\text{id}$, then $n_2=2$, and $\eta$ swaps $v,w$.
\\
Now take $u\in U$. It is fixed by $\eta$. By Lemma \ref{le:3nei}, $\eta$ fixes at most two neighbours of $u$. On the other hand, $\eta$ fixes all of $U,U',U''$, thus $u$ may have at most two neighbours in $U\cup U'\cup U''$. By $3$-connectivity of $G$, $u$ is adjacent to at least one of $v$ or $w$. As $\eta$ swaps $v,w$ and fixes all other vertices of $G$, we deduce that, in fact, $u$ is adjacent to both of $v,w$. Similarly, $v,w$ are both adjacent to every vertex of $G-v-w$. Ultimately, $G-v-w$ is a connected, regular graph of maximum degree $2$, thus it is a cycle. Then $G$ is the $3n$-gonal bipyramid, contradicting $\a(G)=2\z_n$ (recall Remark \ref{re:pp}).

Now suppose instead that $\zeta$ swaps $U,U'$ and fixes $U''$. As above, there exists an automorphism $\eta\in\{\zeta,\v^{n/2}\zeta\}$ of order $2$, that commutes with $\v$, and that fixes every vertex of $U''$. Note that $\eta$ also swaps $U,U'$. We may assume, w.l.o.g., that $\eta(u_i)=u'_i$ for every $1\leq i\leq n$. We consider the map
\[\psi:V(G)\to V(G),\quad u_i\mapsto u_{-i},\quad u'_i\mapsto u'_{-i},\quad u''_i\mapsto u''_{-i+c},\qquad\qquad 1\leq i\leq n,\]
where $\psi$ fixes $v,w$, if they are present, and $c\in\{1,2,\dots,n\}$ is to be determined. Let us prove that $\psi\in\a(G)$. Using the fact that $\v,\eta$ are automorphisms, we write \eqref{eq:psi1}, and similarly $\psi(u'_i)\sim\psi(u'_j)\Leftrightarrow u'_i\sim u'_j$. Moreover, we have
\[\psi(u''_i)\sim\psi(u''_j)\Leftrightarrow u''_{-i+c}\sim u''_{-j+c}\Leftrightarrow\v^{-(i+j)+c}(u''_{j})\sim\v^{-(i+j)+c}(u''_i)\Leftrightarrow u''_{j}\sim u''_i\]
and
\begin{align*}
\psi(u_i)\sim\psi(u'_j)&\Leftrightarrow u_{-i}\sim u'_{-j}\Leftrightarrow\v^{-(i+j)}(u_{j})\sim\v^{-(i+j)}(u'_i)\Leftrightarrow u_{j}\sim u'_i\Leftrightarrow\eta(u'_{j})\sim\eta(u_i)\\&\Leftrightarrow u'_{j}\sim u_i.
\end{align*}
Similarly to the proof of Proposition \ref{p:znodd}, the edges with one endpoint in $U$ and the other in $U''$ form an $s$-regular graph, with $s\in\{1,2,3\}$. We write these edges as
\begin{equation}
	\label{eq:edges}
u_iu''_i,\quad u_iu''_{i+a},\quad u_iu''_{i+b},\qquad 1\leq i\leq n,
\end{equation}
for some $a,b\in\{1,2,\dots,n\}$, where $a=b=0$ for $s=1$, and $b=0$ for $s=2$. Then
\[\psi(u_i)\sim\psi(u''_j)\Leftrightarrow u_{-i}\sim u''_{-j+c}\Leftrightarrow j\in\{i+c,i+c-a,i+c-b\},\]
while $u_i\sim u''_{j}\Leftrightarrow j\in\{i,i+a,i+b\}$. To obtain $\psi\in\a(G)$, we thus impose
\begin{equation}
	\label{eq:0ab}
\{0,a,b\}=\{c,c-a,c-b\}
\end{equation}
modulo $n$. For $s=1$, \eqref{eq:0ab} is satisfied by taking $c=0$. For $s=2$, \eqref{eq:0ab} is satisfied by taking $c=a$. For $s=3$, as seen in the proof Proposition \ref{p:zn4}, \eqref{eq:0ab} is equivalent to $a\equiv 2b$ and $c\equiv a$, or $b\equiv 2a$ and $c\equiv b$. For $s=3$, as seen in the proof Proposition \ref{p:zn4}, the contraction of the subgraph of $G$ generated by the edges \eqref{eq:edges} is the $n/2$-antiprism, and one of $a\equiv 2b$ or $b\equiv 2a$ always holds. Note that, once $c$ has been fixed as above so that $\psi(u_i)\sim\psi(u''_j)\Leftrightarrow u_{i}\sim u''_{j}$, the same choice of $c$ also yields $\psi(u'_i)\sim\psi(u''_j)\Leftrightarrow u'_{i}\sim u''_{j}$. Indeed, for every $a\in\{1,2,\dots,n\}$, we have \[u_i\sim u''_{i+a}\Leftrightarrow \eta(u_i)\sim\eta(u''_{i+a})\Leftrightarrow u'_i\sim u''_{i+a}.\]
Finally, as $\v$ is orientation-preserving, it fixes $v,w$, if these vertices are present. Hence indeed $\psi\in\a(G)$. We now note that
\[\v\psi(u_i)=u_{-i+1}\neq u_{-i-1}=\psi\v(u_i),\]
thus $\psi,\v$ do not commute, contradicting $\a(G)=2\z_n$.

Having inspected both of the above scenarios, we conclude that $n_1\geq 4$, implying $p\geq 4n$ also for $n$ even, as desired.

To see that, for every $n\geq 3$, the only solutions are $M(3)_n$ and $M(3)_n'$, we employed the same techniques as in Propositions \ref{p:znodd} and \ref{p:zn4}. The details are omitted here.
\end{proof}

\section{Tetrahedral, octahedral, and icosahedral symmetry}
\label{sec:toi}

The unique smallest polyhedron with automorphism group $\fs_4$, $2\fs_4$, and $2\fa_5$ is, respectively, the tetrahedron, octahedron, and icosahedron. In case of $2\fa_5$, we know from \cite[Section 5]{klavik2022jordan} that the smallest possible orbit has $12$ vertices, and on the other hand, the only vertex-transitive graph on $12$ vertices with automorphism group $2\fa_5$ is the icosahedron.

The remaining groups from \eqref{eq:gr} are $\fa_5$, $\fa_4$, and $2\fa_4$, that we will focus on next.

\subsection{$\fa_5$}
\begin{prop}
	\label{p:a5}
	Let $G$ be a polyhedron and $\a(G)=\fa_5$. Denote by $p$ the smallest possible number of vertices for $G$. Then $p=60$, and $G$ is the snub dodecahedron.
\end{prop}
\begin{proof}
	It was shown in \cite[Section 5]{klavik2022jordan} that
	\begin{equation}
	\label{eq:60}
	|V(G)|=60n_1+30n_2+20n_3+12n_4,
	\end{equation}
	where $n_2,n_3,n_4\in\{0,1\}$ (this is the analogue of Lemma \ref{le:am+b} for $\fa_5$).
	
	To see this directly, the group $\fa_5$ has no subgroup of index $2$, thus by Lemma \ref{le:index}, every element of $\a(G)$ preserves orientation. Take $u\in G$ and $\v\in\a(G)$, $\v\neq\text{id}$. Suppose that $\v$ fixes $u$. We write the neighbourhood of $u$,
	\[N(u)=\{u_1,u_2,\dots,u_d\},\quad d=\deg_G(u),\]
	arranged in cyclic order around $u$ in the plane immersion of $G$. Since $\v$ is not the identity, it does not fix all of $u_1,u_2,\dots,u_d$. On the other hand, since $\v$ preserves orientation, then we have
	\[\v(u_i)=u_{i+j}\qquad 1\leq i\leq d,\]
	for some fixed $j\in\{1,2,\dots,d-1\}$. It follows that $\st(u)$, the subgroup of automorphisms that fix $u$, is a cyclic group. The only cyclic subgroups of $\fa_5$ are $\z_1,\z_2,\z_3,\z_5$. Correspondingly, every orbit of $G$ has cardinality equal to one of $60,30,20,12$. Moreover, elements in an orbit of cardinality $12,20,30$ lie at the vertices of, respectively, an icosahedron, a dodecahedron, and an Archimedean solid icosidodecahedron. As such, there is at most one orbit for each of these cardinalities. We have recovered \eqref{eq:60}.
		
	Crucially, in \ref{eq:60}, we claim that $n_1\geq 1$. Indeed, if not, then the antipodal map acts on the icosahedral, dodecahedral, and icosidodecahedral orbits (if they are present), thus it is an automorphism. Thereby, $\a(G)\simeq 2\fa_5$, a contradiction. Thus $p\geq 60$. Moreover, if $p=60$, then there is only one orbit, thus $G$ is vertex-transitive (Lemma \ref{le:vtr}). By Lemma \ref{le:c1.5} and Remark \ref{re:pp}, $G$ is either Platonic or Archimedean. Among these solids, only the snub dodecahedron has automorphism group $\fa_5$.
\end{proof}

\subsection{$\fa_4$}

\begin{prop}
	\label{p:a4}
Let $G$ be a polyhedron and $\a(G)=\fa_4$. Denote by $p$ the smallest possible number of vertices for $G$. Then $p=16$, and $G$ is one of the two graphs depicted in Figure \ref{f:q}.
\end{prop}
\begin{proof}
Similarly to Proposition \ref{p:a5}, the following was shown in \cite[Section 5]{klavik2022jordan}. The group $\fa_4$ has no subgroup of index $2$, thus every element of $\a(G)$ preserves orientation. Hence, for every vertex of $G$, the stabiliser is a cyclic group. The only cyclic subgroups of $\fa_4$ are $\z_1,\z_2,\z_3$. Correspondingly, every orbit of $G$ has cardinality equal to one of $12,6,4$. Elements in an orbit of cardinality $4,6$ lie at the vertices of, respectively, a regular tetrahedron and octahedron. As such, there are at most two orbits of cardinality $4$ and at most one of cardinality $6$. That is to say,
\begin{equation}
\label{eq:a4}
|V(G)|=12n_1+6n_2+4n_3,
\end{equation}
where $n_2\in\{0,1\}$ and $n_3\in\{0,1,2\}$.

Crucially, we claim that $n_1\geq 1$. Indeed, $\fs_4$ acts on the tetrahedral and octahedral orbits, if these are present, thus if $n_1=0$, then $\a(G)\not\simeq\fa_4$, a contradiction. It follows that $p\geq 12$.

If $p=12$, then there is only one orbit, thus $G$ is vertex-transitive (Lemma \ref{le:vtr}). By Lemma \ref{le:c1.5} and Remark \ref{re:pp}, $G$ is either Platonic or Archimedean. However, no Platonic or Archimedean solid has automorphism group $\fa_4$. Thus $p\geq 12+4=16$.

Assume that $p=16$. Call $U$ the orbit of cardinality $12$, $U'$ the tetrahedral one, and $G_0$ the subgraph of $G$ spanned by the edges with one endpoint in each orbit. Each vertex of $U$ is adjacent to the same number of vertices $s$ of $U'$, and each vertex of $U'$ is adjacent to the same number of vertices $s'$ of $U$. Thus $s'=3s$. Clearly, $s\geq 1$ due to connectivity. Now $G_0$ is a planar, bipartite graph with $16$ vertices and $12s$ edges, thus $12s\leq 2\cdot 16-4$, i.e., $s\leq 2$.

Since $\fs_4$ acts on $U'$, then $\langle U'\rangle$ is either $\overline{K_4}$ or $K_4$. Assuming it is $K_4$, then since $\langle U\rangle$ and $\langle U'\rangle$ are rtex-transitive graphs, we need to insert three vertices of $U$ inside each face of $K_4$. Again since $\langle U\rangle$ is vertex-transitive, and by $3$-connectivity of $G$, $\langle U\rangle$ is the disjoint union of four triangles. The resulting $G$ is thus obtained from a tetrahedron by gluing either a triangular prism on each face (here $s=1$), or a triangular antiprism (octahedron) on each face (here $s=2$). Both have automorphism group $\fs_4$, so we rule out this case. It follows that $\langle U'\rangle\simeq\overline{K_4}$.

By Lemma \ref{le:vtr}, $\langle U\rangle$ is a vertex-transitive graph. Combining Lemma \ref{le:c1.5}, Lemma \ref{le:orb}, $s\in\{1,2\}$, and the $3$-connectivity of $G$, we are left with the following three scenarios. Either $\langle U\rangle\simeq 6K_2$ and $s=2$; or $\langle U\rangle$ is a disjoint union of equal-length cycles; or $\langle U\rangle$ is a polyhedron.

For the first scenario, we consider $G_0$. We assign the colour white to the vertices of $U$ and black to those of $U'$. Given two black vertices, we claim that there cannot be three white vertices adjacent to both. Otherwise, one of them would lie on two quadrangular regions in $G_0$, and by vertex-transitivity of $\langle U\rangle$, then every white vertices would lie on two quadrangular regions in $G_0$, thus $G_0\simeq K(2,m)$ for some $m\geq 3$, contradiction. Thereby, given two black vertices, there are exactly two white vertices adjacent to both. The resulting $G_0$ is sketched in Figure \ref{f:s2}.
\\
To complete $G$, we need to add a perfect matching between the white vertices. We note that in every plane immersion of $G_0$, every white vertex lies on one quadrangular and one hexagonal region. Since $G$ is $3$-connected, we need to draw the perfect matching within the hexagonal regions, but this is impossible to do, as there are only four hexagonal regions. We discard the first scenario.
\begin{figure}[ht]
	\centering
	\includegraphics[width=4cm]{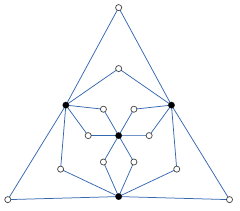}
	\caption{The graph $G_0$ when $s=2$.}
	\label{f:s2}
\end{figure}

Second scenario, for $s=1$. Here $\langle U\rangle$ is $2$-regular, $\langle U'\rangle\simeq\overline{K_4}$, $s=1$, and $s'=3$. Then $G$ is a $3$-regular polyhedron. It has $16$ vertices, $24$ edges, and $10$ faces. Then its dual $G^*$ has $10$ vertices, and $\a(G^*)\simeq\fa_4$, contradicting Remark \ref{re:ban}.% its dual $G^*$ is a maximal planar graph with $10$ vertices. Recall that $\a(G^*)\simeq\a(G)$. However, no maximal planar graph exists with $10$ vertices and automorphism group $\fa_4$.

Second scenario, for $s=2$. Referring again to Figure \ref{f:s2}, we will obtain $G$ by adding equal-length cycles between the white vertices, with each white vertex lying on exactly one of these cycles. One way is to add a triangle inside each hexagonal region. However, the resulting graph has automorphism group $\fs_4$. Any other way to add the cycles must include adding the white diagonal to a quadrangular region of $G_0$. We note that such an edge may lie on a $6$-cycle or on a $12$-cycle. The $6$-cycle includes all neighbours of a black vertex, but then, by planarity of $G$, there cannot be another $6$-cycle consisting of the remaining $6$ white vertices. For the $12$-cycle, we see that, for every hexagonal region of $G_0$, there are three white vertices, that must thus be consecutive along the $12$-cycle, as the cycle may enter and exit each hexagonal region of $G_0$ once only. Then up to isomorphism, there is only one way to add the $12$-cycle, but the resulting graph has automorphism group $\d_4$. We discard the second scenario.

Third scenario, $\langle U\rangle$ is a polyhedron on $12$ vertices. By Lemma \ref{le:sub} and Remark \ref{re:pp}, $\langle U\rangle$ is Platonic or Archimedean. Thus $\langle U\rangle$ is the cuboctahedron, icosahedron, and truncated tetrahedron.
%Now $\langle U\rangle$ is a vertex-transitive graph. Combining Lemma \ref{le:c1.5}, $s=1$, and the $3$-connectivity of $G$, we deduce that $\langle U\rangle$ is either a disjoint union of cycles of equal length, or a disjoint union of isomorphic Platonic solids, or Archimedean solids, or prisms, or antiprisms.
%Now suppose that $\langle U\rangle$ is the disjoint union of: either three tetrahedra, or two octahedra, or two triangular prisms. Since $G$ is $3$-connected, at least three vertices of $U'$ lies in the external region of $\langle U\rangle$, and each is adjacent to at least two components of $\langle U\rangle$. As $s'=3$, this contradicts planarity.
%Due to Lemma \ref{le:sub} and Remark \ref{re:pp}, $\langle U\rangle$ cannot be the hexagonal prism or antiprism. The only remaining options for $\langle U\rangle$ are Platonic and Archimedean solids on $12$ vertices, namely, the cuboctahedron, icosahedron, and truncated tetrahedron. 
\\
Up to isomorphism, there is only one way to add the tetrahedral orbit to the cuboctahedron, i.e., 
gluing a tetrahedron on four pairwise non-adjacent triangular faces. The resulting graph has automorphism group $\fs_4$, so we rule out this case.
\\
Up to isomorphism, there is only one way to add the tetrahedral orbit to the icosahedron. The resulting graph is $Q(1)$, depicted in Figure \ref{f:q1}. 
\\
If instead $\langle U\rangle$ is the truncated tetrahedron, the tetrahedral orbit may be added either by gluing a pyramid on each triangular face of $\langle U\rangle$ (here the resulting graph has automorphism group $\fs_4$, so we rule out this possibility), or by inserting each of the four new vertices inside a distinct hexagonal face of $\langle U\rangle$. Denoting a hexagon by $u_1,u_2,\dots,u_6$, then up to isomorphism, a new vertex may be adjacent to $u_1,u_2,u_3$, or to $u_1,u_2,u_4$, or to $u_1,u_3,u_5$. The first two options yield $\a(G)\simeq\z_4$, so we rule them out. The third option yields the graph $Q(2)$ depicted in Figure \ref{f:q2}.
\end{proof}

\subsection{$2\fa_4$}
\begin{lemma}
	Let $G$ be a polyhedron and $\a(G)=2\fa_4$. Denote by $p$ the smallest possible number of vertices for $G$. Then $p=20$, and $G$ is one of the two graphs depicted in Figure \ref{f:r}.
\end{lemma}
\begin{proof}
Here we have \cite[Section 5]{klavik2022jordan} (consistent with \eqref{eq:a4})
\begin{equation}
	\label{eq:86}
|V(G)|=24n_1+12n_2+8n_3+6n_4,
\end{equation}
where $n_3,n_4\in\{0,1\}$, and the orbits of cardinalities $6,8$, if present, lie at the vertices of a regular octahedron and cube respectively.

There cannot be only one orbit, because, after applying Lemma \ref{le:c1.5}, we note that no Platonic solid, Archimedean solid, prism, or antiprism has automorphism group $2\fa_4$. We may thus assume that there are exactly two orbits $U$ and $U'$, with $|U'|<|U|$. Adopting the strategy of Proposition \ref{p:a4}, let $G_0$ be the subgraph of $G$ spanned by the edges with one endpoint in each orbit. We define the positive integers $s,s'$ such that each vertex of $U$ is adjacent to $s$ vertices of $U'$, and each vertex of $U'$ is adjacent to $s'$ vertices of $U$.

Let $|U|=8$ and $|U'|=6$. Then $2\fs_4$ acts on both orbits, and we may exclude this case.%The graph $\langle U\rangle$ is either the octahedron or $\overline{K_6}$, and $\langle U'\rangle$ is either the cube or $\overline{K_8}$. One of these two graphs must be empty, due to planarity of $G$, thus there are three cases in total for $\langle U\rangle$, $\langle U'\rangle$. As usual, $G_0$ will denote the bipartite subgraph of $G$ spanned by the edges with one endpoint in each orbit. Imposing that each vertex of $U$ is adjacent to $s$ vertices of $U'$, and each vertex of $U'$ is adjacent to $s'$ vertices of $U$, we obtain $s=4$ and $s'=3$. First case, we start with an octahedron and glue a tetrahedron on each face, obtaining the Catalan solid triakis octahedron. Second case, we start with a cube and glue a square pyramid on each face, obtaining the Catalan solid tetrakis hexahedron. Both have automorphism group $2\fs_4$. The third case is obtained by removing the octahedron edges $E(\langle U\rangle)$ in the first case, or equivalently, the cube edges $E(\langle U'\rangle)$ in the second case. The resulting graph is the Archimedean solid cuboctahedron, with automorphism group $2\fs_4$. Hence we exclude the case $|U|=6$ and $|U'|=8$.

Let $|U|=12$ and $|U'|=6$. Here $s'=2s$. Now $G_0$ is a planar, bipartite graph with $18$ vertices and $12s$ edges, thus $12s\leq 2\cdot 18-4$, so that $s\leq 2$.

Since $2\fs_4$ acts on $U'$, then $\langle U'\rangle$ is either  $\overline{K_6}$, or $3K_2$, or the octahedron. Assume that it is the octahedron. Given the options for $s,s'$, and the vertex-transitivity of the orbits, the resulting $G$ is obtained from an octahedron by taking four pairwise non-adjacent faces, and either gluing a triangular prism on each (here $s=1$), or a triangular antiprism (octahedron) on each (here $s=2$). However, both options yield the automorphism group $\fs_4$, and we discard this case.

If $\langle U'\rangle\simeq 3K_2$, then since $\langle U\rangle$ is regular and has $12$ vertices, we compute
\[|E(G)|=|E(\langle U\rangle)|+|E(\langle U'\rangle)|+|E(G_0)|\equiv 0+3+12s\equiv 3\pmod 6.\]
Seeing as $|V(G)|=18$, by Euler's formula we deduce that $G$ has an odd number of faces. Thus $G^*$ has an odd number of vertices, and automorphism group $2\fa_4$, contradicting \eqref{eq:86}. The only remaining option is $\langle U'\rangle\simeq\overline{K_6}$. By $3$-connectivity of $G$, we deduce that $s'\geq 3$, and combining this with $s\leq 2$ and $s'=2s$, we obtain $s=2$ and $s'=4$.

As in the proof of Proposition \ref{p:a4}, combining Lemma \ref{le:c1.5}, Lemma \ref{le:orb}, Lemma \ref{le:sub}, and Remark \ref{re:pp}, there remain three scenarios for $\langle U\rangle$, namely $6K_1$, a $2$-regular graph, or one of the two Archimedean solids on $12$ vertices (the icosahedron is impossible, since it has only triangular faces, but $s'=4$).

First scenario, $\langle U\rangle\simeq 6K_1$. Here $G$ has $18$ vertices and $30$ edges, thus $14$ faces. Then $G^*$ has $14$ vertices, contradicting Remark \ref{re:ban}. We discard the first scenario.

Second scenario, $\langle U\rangle$ is $2$-regular. Then $G$ is a $4$-regular polyhedron, with $18$ vertices and $36$ edges, thus $20$ faces. It follows that $G^*$ is a $3$-connected quadrangulation, with $20$ vertices and $36$ edges. Since $\a(G^*)\simeq 2\fa_4$, then by \eqref{eq:86}, we see that $G^*$ has orbits ${U^*}$ and ${U^*}'$, or cardinalities $12$ and $8$ respectively. By the handshaking lemma,
\[72=\sum_{v\in V(G^*)}\deg(v)=12a+8b,\qquad a,b\geq 0.\]
By planarity, $3\leq\max\{a,b\}\leq 5$. The only possible case is $a=4$ and $b=3$, i.e., $G^*$ has $12$ vertices of degree four, that we will colour white, and $8$ of degree $3$, that we will colour black.
\\
We define the positive integers $s^*,{s^*}'$, such that each vertex of $U^*$ is adjacent to $s^*$ vertices of ${U^*}'$, and each vertex of ${U^*}'$ is adjacent to ${s^*}'$ vertices of $U^*$. Then $3s^*=2{s^*}'$, and $12s^*\leq 2\cdot 20-4$, thus $s^*=2$ and ${s^*}'=3$. It follows that every black vertex is adjacent only to white vertices.
\\
Thereby, we deduce that $G^*$ has $x$ faces with two non-adjacent black vertices, $y$ faces with exactly one black vertex, and $z$ completely white faces, where $x,y,z$ are non-negative integers satisfying $x+y+z=18$. These faces correspond naturally to the vertices of $G$. As $|U|=12$ and $|U'|=6$, then $x,y,z$ are all multiples of $6$. Each black vertex lies on three faces, thus counting the black vertices on every face yields
\[24=3\cdot 8=2x+y.\]
Thus $x\leq 12$. Moreover, since $y\leq 18$, then $x\geq 3$. As $x$ is a multiple of $6$, we have $x\in\{6,12\}$. If $x=6$, then $y=12$ and $z=0$. If $x=12$, then $y=0$ and $z=6$. We observe that this last case is impossible, since no completely white face may be adjacent to a face with two non-adjacent black vertices. Ultimately, we deduce that
\[x=6, \quad y=12, \quad\text{and}\quad z=0.\]
Then the $12$ faces with exactly one black vertex correspond to the elements of $U$, and the $6$ faces with two non-adjacent black vertices correspond to the elements of $U'$. We have already seen that $\langle U'\rangle\simeq\overline{K_6}$. Accordingly, in $G^*$, every face with two non-adjacent black vertices is adjacent only to faces with exactly one black vertex. Given a black vertex $u$, the colours of the vertices on the three faces containing $u$ are shown in Figure \ref{f:ggs}. Around the vertex labelled $v$, the cyclic order of colours for its neighbours is white, black, white, black, but around the vertex $w$, it is white, white, black, black. We have reached a contradiction.
\begin{figure}[ht]
	\centering
	\includegraphics[width=2cm]{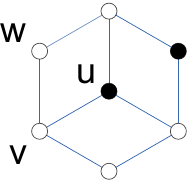}
	\caption{The faces containing the vertex $u\in\ V(G^*)$.}
	\label{f:ggs}
\end{figure}

We now address the third scenario. If $\langle U\rangle$ is the cuboctahedron, then $G$ is constructed by gluing a square pyramid in each quadrangular face of $\langle U\rangle$. However, the resulting automorphism group is $2\fs_4$. If instead $\langle U\rangle$ is the truncated tetrahedron, we need to insert the six vertices of $U'$ inside of the four hexagonal faces of $\langle U\rangle$. By the vertex-transitivity of $\langle U\rangle$, we insert two vertices inside each of three hexagonal faces, but then the resulting $G$ has exactly one hexagonal face, implying $\a(G^*)\not\simeq 2\fa_4$. Having inspected all scenarios, we conclude that $p\geq 20$.

%Combining Lemma \ref{le:c1.5}, $s\leq 2$, and the $3$-connectivity of $G$, then $\langle U\rangle$ is either $6K_2$, or a disjoint union of cycles of equal length, or a disjoint union of isomorphic Platonic solids, or Archimedean solids, or prisms, or antiprisms. Similarly, $\langle U'\rangle$ is one of $\overline{K_6}$, $3K_2$, $2K_3$, or the octahedron.

%As in the proof of Lemma \ref{le:a4}, we rule out the cases where $\langle U\rangle$ is disconnected

%The graph $\langle U\rangle$ is either the octahedron or $\overline{K_6}$. As in the proof of Lemma \ref{le:a4}, since $\langle U\rangle$ is vertex-transitive, and since $\a(G)$ is a subgroup of $\a(\langle U\rangle)$, and recalling Remark \ref{re:pp}, we conclude that $\langle U'\rangle$ is either the cuboctahedron, or icosahedron, or truncated tetrahedron, or $\overline{K_{12}}$. 

%Since $s'\leq 2$, then by $3$-connectivity of $G$, we have $\langle U'\rangle\not\simeq\overline{K_{12}}$. Now by planarity of $G$, we have $\langle U\rangle\simeq\overline{K_{6}}$. Then by $3$-connectivity of $G$, we find $s=4$. We may thus rule out the case of $\langle U'\rangle$ being the icosahedron, since its faces are all triangles. If we glue a square pyramid on each of the six quadrangular faces of the cuboctahedron, we obtain a graph of automorphism group $2\fs_4$. The only remaining case for $\langle U'\rangle$ is the truncated tetrahedron. It has only four non-triangular faces where we can insert the six vertices of $U$. Since $2\fs_4$ acts on $U$, we have reached a contradiction. Hence we exclude the case $|U|=6$ and $|U'|=12$.

Now let $|U|=12$ and $|U'|=8$. As we have seen above, here we have $s=2$ and $s'=3$.

Since $2\fs_4$ acts on $U'$, then $\langle U'\rangle$ is either  $\overline{K_8}$, or $4K_2$, or the cube (we rule out $2K_4$ via Lemma \ref{le:orb}).

Suppose that $\langle U'\rangle$ is the cube. As $s=2$ and $s'=3$, we insert two vertices of $U$ inside each cube face. By $3$-connectivity of $G$, the only option is to glue a triangular prism onto each cube face. These prisms may be each glued in either of two rotations. However, considering the mutual distances in $\langle U\rangle$ between pairs of vertices, the only feasible option is, on each pair of adjacent cube faces, the corresponding prisms are rotated in opposite ways. The resulting polyhedron is $G=R(1)$, illustrated in Figure \ref{f:r1}.

Henceforth, we may assume that $\langle U'\rangle\in\{\overline{K_8},4K_2\}$. By Remark \ref{re:ban}, $G$ has at least $20$ faces, thus by Euler's formula, at least $38$ edges. Then
\[38\leq|E(G)|=|E(\langle U\rangle)|+|E(\langle U'\rangle)|+|E(G_0)|\leq|E(\langle U\rangle)|+4+24,\]
so that $|E(\langle U\rangle)|\geq 10$. Combining this inequality with Lemma \ref{le:c1.5}, Lemma \ref{le:orb}, Lemma \ref{le:sub}, and Remark \ref{re:pp}, we see that $\langle U\rangle$ is either $2$-regular, or one of the two Archimedean solids on $12$ vertices, or the icosahedron.

Suppose that $\langle U\rangle$ is $2$-regular. Then $38\leq|E(G)|=12+|E(\langle U'\rangle)|+24$, implying $\langle U'\rangle\simeq 4K_2$. Ultimately, $G$ has $20$ vertices and $40$ edges, thus $22$ faces. Then the dual polyhedron $G^*$ has $22$ vertices, and automorphism group $2\fa_4$, contradicting \eqref{eq:86}.

Let $\langle U\rangle$ be the cuboctahedron. Since $s=2$, $s'=3$, $G$ is planar, and $\langle U'\rangle$ is vertex-transitive, we need to glue a tetrahedron in each triangular face of $\langle U\rangle$. The resulting automorphism group is $2\fs_4$, and we discard this case.

Let $\langle U\rangle$ be the truncated tetrahedron. Combining $s=2$, $s'=3$, the planarity of $G$, and the vertex-transitivity of $\langle U'\rangle$, we need to insert two vertices of $\langle U'\rangle$ inside each hexagonal face of $\langle U\rangle$. By vertex-transitivity of $\langle U\rangle$, and by planarity of $G$, the only option is, for each hexagonal face, three consecutive vertices along the face are adjacent to one of the new vertices added inside the face, and the remaining three to the other new vertex. Choosing the three consecutive vertices arbitrarily in the first hexagonal face, and combining the three choices for each of the remaining three hexagonal faces, yields $27$ candidates for $G$, or $6$ up to isomorphism. For these, the automorphism groups are $\z_1,\z_1,\z_2,\z_2,\z_4,\d_4$. Adding an edge between each pair of new vertices in each of the hexagonal faces (i.e., here $\langle U'\rangle\simeq 4K_2$) does not alter the above automorphism groups. We may discard this case.

Finally, let $\langle U\rangle$ be the icosahedron. Combining $s=2$, $s'=3$, the planarity of $G$, and the vertex-transitivity of $\langle U\rangle$ and $\langle U'\rangle$, we need to glue tetrahedra to eight pairwise non-adjacent faces of the icosahedron. Up to isomorphism, there is only one way to do so, and the resulting graph is $G=R(2)$, illustrated in Figure \ref{f:r2}.
%Suppose that $\langle U\rangle$ is the octahedron. By planarity of $G$, it follows that $\langle U'\rangle\simeq \overline{K_{12}}$. By $3$-connectivity of $G$, each vertex of $U'$ is adjacent to at least three vertices of $U$, implying $s=4$. Then inside every face of $\langle U\rangle$ there is at most one vertex of $U'$, but $U$ has only eight faces, a contradiction. 
%We need to insert $12$ vertices in the $8$ faces of $\langle U\rangle$, in such a way that all faces with at least one vertex inside contain the same number, and moreover, each vertex of $U'$ is adjacent to the same number of vertices of $U$. Since every face of $\langle U\rangle$ is triangular, the only option is to take four faces that are pairwise non-adjacent, and glue either a triangular prism on each, or an octahedron on each. %Both resulting polyhedra have automorphism group $\fs_4$.
\end{proof}

\appendix

\section{Special solutions}
\label{app:a}

\begin{figure}[ht]
	\centering
	\includegraphics[width=1.75cm]{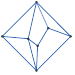}
	\hspace{0.25cm}
	\includegraphics[width=1.75cm]{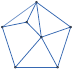}
	\hspace{0.25cm}
	\includegraphics[width=1.75cm]{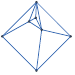}
	\hspace{0.25cm}
	\includegraphics[width=1.75cm]{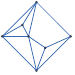}
	\hspace{0.25cm}
	\includegraphics[width=1.75cm]{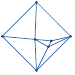}
	\hspace{0.25cm}
	\includegraphics[width=1.75cm]{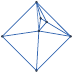}
	\hspace{0.25cm}
	\includegraphics[width=1.75cm]{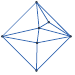}
	\caption{The seven polyhedra of smallest order and automorphism group $\z_1$.}
	\label{f:sp1}
\end{figure}

\begin{figure}[ht]
	\centering
	\begin{subfigure}{0.48\textwidth}
		\centering
		\includegraphics[width=1.75cm]{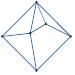}
		\hspace{0.25cm}
		\includegraphics[width=1.75cm]{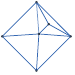}
		\caption{$\z_2$.}
		\label{f:sp2}
	\end{subfigure}
	\begin{subfigure}{0.48\textwidth}
		\centering
		\includegraphics[width=1.75cm]{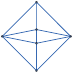}
		\hspace{0.25cm}
		\includegraphics[width=1.75cm]{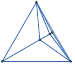}
		\caption{$\d_2$.}
		\label{f:sp3}
	\end{subfigure}
	\caption{The solutions for $\z_2$ and $\d_2$.}
	\label{f:sp23}
\end{figure}

\begin{figure}[ht]
	\centering
	\begin{subfigure}{0.63\textwidth}
		\centering
		\includegraphics[width=1.75cm]{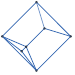}
		\hspace{0.25cm}
		\includegraphics[width=1.75cm]{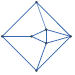}
		\hspace{0.25cm}
		\includegraphics[width=1.75cm]{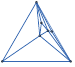}
		\hspace{0.25cm}
		\includegraphics[width=1.75cm]{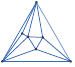}
		\caption{$\d_3$.}
		\label{f:sp4}
	\end{subfigure}
	\begin{subfigure}{0.17\textwidth}
		\centering
		\includegraphics[width=1.75cm]{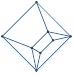}
		\caption{$2\d_2$.}
		\label{f:sp5}
	\end{subfigure}
	\begin{subfigure}{0.17\textwidth}
		\centering
		\includegraphics[width=1.75cm]{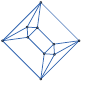}
		\caption{$2\d_4$.}
		\label{f:sp6}
	\end{subfigure}
	\caption{The solutions for $\d_3$, $2\d_2$, and $2\d_4$.}
	\label{f:sp456}
\end{figure}

The solutions claimed in Table \ref{t:1} for the special cases $\a(G)\in\{\z_1,\z_2,\d_2,\d_3,2\d_2,2\d_4\}$ are depicted in Figures \ref{f:sp1}, \ref{f:sp23}, and \ref{f:sp456}.

\section{Hamiltonian, outerplanar graphs}
\label{app:b}

Recall the notation $\h$ for the class of Hamiltonian, outerplanar graphs. Their basic properties were presented in Section \ref{sec:ho}.

\begin{prop}
	Let $H\in\h$. Then
	\[\a(H)\in\{\z_n,\d_n\}.\]
	In each case, the minimal number $X'$ of vertices for such a graph $H$, and the full set $Y'$ of realisations are listed in Table \ref{t:2}.
\end{prop}

	\begin{table}[ht]
		\[\begin{array}{|c||c|c|c|c|c|}
			\hline
			&\z_1&\z_2&\d_2&\z_n,\ n\geq 3&\d_n,\ n\geq 3\\\hline
			X'&6&5&4&3n&n\\\hline
			Y'&H_1&H_2,H_2'&\text{diamond graph}&L_n&n\text{-cycle}\\\hline
		\end{array}\]
		\caption{The minimal order $X'$ for $H\in\h$ with a given automorphism group, and the full set of corresponding realisations $Y'$. The graph $H_1$ is given by the hexagon $u_1,u_2,u_3,u_4,u_5,u_6$ and diagonals $u_1u_3$ and $u_1u_4$. The graphs $H_2$ and $H_2'$ are obtained from a pentagon by adding, respectively, one or two diagonals inside (that do not cross). The graphs $L_n$ are illustrated in Figure \ref{f:l}.}
		\label{t:2}
	\end{table}

\begin{figure}[ht]
	\centering
	\includegraphics[width=2.5cm]{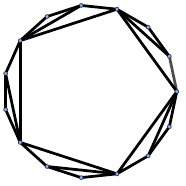}
	\caption{$L_5$.}
	\label{f:l}
\end{figure}

\begin{proof}
	Let $H$ be a Hamiltonian, outerplanar graph, with $p$ vertices. It has a unique Hamiltonian cycle \cite{syslo1979characterizations}, that we will denote by
	\[C : u_1,u_2,\dots,u_p\]
	(taking indices modulo $p$). Thus $C$ is fixed by every automorphism of $H$. Hence indeed $\a(H)\in\{\z_n,\d_n\}$.
	
	One computes by hand $X',Y'$ for the groups $\z_1,\z_2,\d_2$ (it suffices to draw the few members of $\h$ with up to $6$ vertices).
	
	Next, we note that, for $n\geq 3$, $\a(H)$ contains an $n$-rotation, that in particular has no fixed points. Thereby, $n\mid p$. In particular, $p\geq n$. We also note that, for every $n\geq 3$, the $n$-cycle satisfies this lower bound, and has automorphism group $\d_n$.
	
	Now let $\a(H)\simeq\z_n$, $n\geq 3$. Recall Lemma \ref{le:ho}: since $H\in\h$, then $H$ is obtained by adding to $C$ internal diagonals that do not cross. As we have just seen, $H$ cannot be a cycle, hence there is at least one such diagonal. On the other hand, suppose that there exists $i$ satisfying $2\leq i\leq p-2$ and
	\[u_pu_{i}\in E(H).\]
	Since $\z_n$ acts on $H$, and $n\mid p$, then there exists a positive integer $a$ such that we actually have
	\[u_{ja}u_{ja+i}\in E(G) \qquad \text{ for every integer } j.\]
	By planarity of $H$, we deduce that
	\[a\geq i \qquad \text{ and }\qquad a\mid (p/n).\]
	
	We write $p=b\cdot a\cdot n$, where $b$ is a positive integer. We have $a\geq i\geq 2$. The smallest possible value for $p$ is thus $2n$, achieved for $b=1$ and $a=i=2$. Up to isomorphism, here $H$ is obtained from $C$ by adding the $p/2$ cycle
	\[u_2,u_4,\dots,u_p.\]
	The corresponding automorphism group is $\d_{n}$, so we rule out this case.
	
	The next smallest option is $p=3n$. Then, so far, we have constructed (up to isomorphism) the graph
	\[H':=C+u_pu_3+u_3u_6+u_6u_9+\dots+u_{p-3}u_p.\]
	We note that $\a(H')=\d_n$, so that we need to add further edges. By planarity, and arguing as above, one may add either the edges
	\[u_pu_2,u_3u_5,u_6u_8,\dots,u_{p-3}u_{p-1},\]
	or the edges
	\[u_1u_3,u_4u_6,u_7u_9,\dots,u_{p-2}u_{p}.\]
	Either option yields a graph isomorphic to $L_n$. We conclude that, indeed, for every $n\geq 3$, we have $X'(\z_n)=3n$ and $Y'(\z_n)=\{L_n\}$.
\end{proof}

Note that, for every $n\geq 3$, if we add to $L_n$ a cycle including all $n$ vertices of degree $2$, in such a way that the resulting graph is planar (i.e., taking for these degree $2$ vertices the same order as around the Hamiltonian cycle of $L_n$), then the resulting graph is $M(1)_n$. Moreover, $\a(L_n)\simeq\a(M(1)_n)\simeq\z_n$.

\paragraph{Future directions.}
From the last remark, the following problem arises naturally. Let $G$ be a Hamiltonian {\em polyhedron} with $\a(G)\in\{\z_n,\d_n\}$, $n\geq 3$. We wish to construct $G$ starting from a Hamiltonian, outerplanar graph $H$ with same number of vertices and same automorphism group, by only adding edges (that are all external to the Hamiltonian cycle of $H$, and such that, however we add one of these edges, the resulting graph is no longer outerplanar). When is this construction possible, and when is $H$ unique up to isomorphism?

%\clearpage
\paragraph{Acknowledgements.}
Riccardo W. Maffucci was partially supported by Programme for Young Researchers `Rita Levi Montalcini' PGR21DPCWZ \textit{Discrete and Probabilistic Methods in Mathematics with Applications}, awarded to Riccardo W. Maffucci.
\\
The author is a member of the Gruppo Nazionale per le Strutture Algebriche, Geometriche e le loro Applicazioni (GNSAGA) of Indam, Italy.

%\clearpage
%\addcontentsline{toc}{section}{References}
\bibliographystyle{abbrv}
\bibliography{minaut}
\end{document}